\documentclass[11pt,reqno]{amsart}

\usepackage{amsmath,amsfonts,amsthm,amssymb,graphicx,cite,enumitem}
\usepackage[margin=1.1in]{geometry}
\usepackage{latexsym,mathtools}
\usepackage{needspace}
\usepackage[font=small,labelfont=sc,labelsep=period,justification=centering,margin=0pt]{caption}
\usepackage{hyperref}
\hypersetup{hidelinks}

\newtheorem{Theorem}{Theorem}[section]
\newtheorem{Lemma}[Theorem]{Lemma}
\newtheorem{Proposition}[Theorem]{Proposition}
\newtheorem{Corollary}[Theorem]{Corollary}
\theoremstyle{definition}
\newtheorem{Definition}[Theorem]{Definition}
\theoremstyle{remark}

\numberwithin{equation}{section}
\allowdisplaybreaks

\DeclareMathOperator{\Rea}{Re}
\DeclareMathOperator{\ess}{ess}
\newcommand{\A}{\mathcal A}
\newcommand{\K}{\mathcal K}

\newcommand{\R}{\mathbb R}
\newcommand{\C}{\mathbb C}

\author[R.M. Chen]{Robin Ming Chen}
\address{Department of Mathematics, University of Pittsburgh, Pittsburgh, PA 15260, USA.}
\email{mingchen@pitt.edu}

\author[T. Dai]{Tian Dai}
\address{Department of Mathematics, University of Pittsburgh, Pittsburgh, PA 15260, USA.}
\email{tid34@pitt.edu}

\author[Z. Lin]{Zhiwu Lin}
\address{Department of Mathematics, Fudan University, 200433, China.}
\email{zwlin@fudan.edu.cn}

\author[D. Wang]{Dehua Wang}
\address{Department of Mathematics, University of Pittsburgh, Pittsburgh, PA 15260, USA.}
\email{dhwang@pitt.edu}

\title[Stability of $\beta$-plane steady flows]{On the stability and instability of a family of $\beta$-plane steady flows}
\date{}

\begin{document}

\begin{abstract}
In this paper, the stability of a family of $\beta$-plane steady flows is studied. In particular, the linearized vorticity equation is considered for a family of steady Rossby waves on rectangular periodic domains $\mathbb{T}_{2k\pi/\lambda}\times\mathbb{T}_{2s\pi/\lambda}$. For $\lambda>1$ and every horizontal period multiplier $k\ge2$, it is proved that the linearized operator is either spectrally unstable or Hamiltonian structurally unstable. The proofs are based on a streamline projection estimate, the Hamiltonian index theorem, and the fact that the essential spectrum covers the entire imaginary axis. A second result establishes spectral instability for sufficiently small $\beta>0$ by a perturbative argument.
\end{abstract}

\maketitle

\section{Introduction}
The latitudinal variation of the Coriolis parameter plays a central role in large-scale atmospheric and oceanic motion. On the $\beta$-plane, this variation produces Rossby waves and changes the interaction between waves and mean flows. Rossby's original work \cite{Rossby1939} connected planetary vorticity with the propagation of large-scale disturbances. Rhines \cite{Rhines1975} later showed how wave propagation can affect the transfer of energy to large scales and the formation of zonal flows. These ideas remain central to geophysical fluid dynamics (see \cite{Pedlosky1987,Vallis2017}). A natural mathematical question is whether the resulting wave patterns are stable and how their stability differs from that of the shear flows obtained when the $\beta$ effect is absent.

We study this question for an explicit family of steady solutions of the two-dimensional incompressible Euler equation on the $\beta$-plane. On $\R^2$ the velocity satisfies
\begin{equation}\label{Euler-b}
\begin{cases}
 \mathbf{u}_t+ \mathbf{u} \cdot\nabla \mathbf{u}=-\nabla p-\beta y
 \begin{pmatrix}
  -u_2\\
  u_1
\end{pmatrix}, \\
\nabla \cdot \mathbf{u} =0,
\end{cases}
\end{equation}
where $\mathbf{u} = (u_1,u_2)$ is the velocity, $p$ is the pressure, and $\beta>0$ is the meridional gradient of the Coriolis parameter. Denoting the streamfunction by $\psi$ and the vorticity by $\omega$, we use the convention $\mathbf{u}=\nabla^\perp \psi=(\psi_y,-\psi_x)$ and $\omega =\partial_x u_2-\partial_y u_1=-\Delta\psi$. The corresponding vorticity equation is
\begin{equation}\label{Euler-b-vor}
\omega_t+ \mathbf{u} \cdot \nabla \omega = -\beta u_2.
\end{equation}
In geophysical fluid dynamics, \eqref{Euler-b-vor} is known as the barotropic vorticity equation. Equivalently,
\begin{equation}\label{Euler-b-vor-geo}
Q_t + \mathbf{u} \cdot \nabla Q = 0,
\end{equation}
where $Q=\omega+\beta y$ is the potential vorticity. A time-independent streamfunction gives a steady solution whenever $Q$ is a function of $\psi$, since $\mathbf u\cdot\nabla\psi=0$. This leads to the equilibrium equation
\[
 Q =F(\psi)\quad \text{or} \quad -\Delta \psi=F(\psi)-\beta y.
\]
For example, the linear relation $F(\psi)=\lambda^2\psi$ gives the exact family
\[
\psi_\varepsilon(x,y)
=\frac{\beta}{\lambda^2}y
-\frac{\varepsilon\beta}{\lambda}\sin(\lambda y)
+\frac1\lambda\cos(\lambda x),
\]
where $\varepsilon\ge0$ and $\lambda>0$. For $\varepsilon=0$, the uniform zonal current offsets the westward propagation of the Rossby wave \cite{Rossby1939,Lorenz1972,White1986}. We study the case $\varepsilon=1$, for which the streamfunction is
\begin{equation}\label{PVequilibria}
\psi_{\beta,\lambda}(x,y)
=\frac{\beta}{\lambda^2}y
-\frac{\beta}{\lambda}\sin(\lambda y)
+\frac1\lambda\cos(\lambda x),
\end{equation}
The velocity and vorticity have period $2\pi/\lambda$ in each variable. The streamfunction and potential vorticity are defined on the covering space, since both contain a term linear in $y$. We fix the mean velocity at $(\beta/\lambda^2,0)$, so the perturbation velocity is determined by its vorticity.

\subsection{Related work}
The present work concerns the stability of two-dimensional steady flows. The researches about stability of two-dimensional steady flows has its roots in the work of Helmholtz, Kelvin and Rayleigh on inviscid flows and in the work of Orr, Sommerfeld and Tollmien on viscous shear flows. We refer to \cite{Chandrasekhar,Drazin} for the classical theory. For a linear Hamiltonian system $u_t = JL u$, where $J$ is anti-self-dual, and $L$ is bounded and symmetric with finite negative index $n^{-}(L)$, the index theorem of Lin and Zeng \cite{lin2022instability} relates the negative index $n^{-}(L)$ to the dimensions of generalized eigenspaces of eigenvalues of $JL$. This index theorem plays a fundamental role in proving Theorem \ref{thm:main}.

There has been extensive studies on the stability of flows on the $\beta$-plane. For an inviscid zonal shear $U(y)$ on the $\beta$-plane, the Rayleigh--Kuo criterion requires $\beta-U''(y)$ to change sign for an exponentially growing normal mode to exist \cite{Kuo1949,Pedlosky1987}. For the sinusoidal profile, they determined the stability boundary as a function of the zonal wave number and $\beta$. Wei, Zhang and Zhu \cite{WeiZhangZhu2020} established linear inviscid damping for classes of zonal shears under suitable spectral assumptions. For the viscous $\beta$-plane equation, Chen, Dai, Wang, and Wang \cite{ChenDaiWangWang2026} established long-wave stability and instability criteria for periodic shear flows, describing the interaction between viscosity, shear, and planetary rotation. Another notable nonlinear orbitary stability result is due to Cao, Wang, and Zuo \cite{CaoWangZuo2027}, who proved the nonlinear orbital stability of degree-$2$ Rossby--Haurwitz waves using a variational approach based on rearrangements of the absolute vorticity. Their work concerns the Euler equation on the rotating sphere, rather than $\beta$-plane approximation.

For non-parallel steady plane flows, the spectral analysis is more difficult because Fourier expansion in one variable cannot reduce the problem to a scalar ordinary differential equation. Lin \cite{lin2004ideal} developed stability and instability criteria using an auxiliary elliptic operator. For the Kelvin--Stuart cat's-eye family, Liao, Lin, and Zhu \cite{lin2023catseye} proved nonlinear orbital stability under co-periodic perturbations and linear instability under multi-periodic and modulational perturbations. Their multi-periodic instability argument uses a separable Hamiltonian structure and the nonnegativity of the energy form on the odd-parity subspace. They reduce the instability problem to finding a negative direction of an auxiliary elliptic quadratic form involving a streamline projection, and construct suitable test functions using the geometry of the streamlines. However, this argument cannot be applied directly to the present problem. Unfortunately, the same approach does not apply to our case. Although the linearized system around \eqref{PVequilibria} is also a separable Hamiltonian system with similar even-odd decomposition (See \eqref{Linearizedquation}), the energy operator has negative directions in both $x$-parity subspaces when $k\ge2$. We therefore resort to the index theorem on suitable subspaces to obtain the results. More recently, Cao-Labora, Colombo, Dolce, and Ventura \cite{CaoLaboraEtAl2026} proved spectral instability of two-dimensional Taylor--Green vortices by combining a finite-dimensional determinant criterion with a rigorous computer-assisted argument.

A related line of research in geophysical fluid dynamics concerns the stability of finite-amplitude Rossby waves.  Lorenz \cite{Lorenz1972} studied the barotropic instability of a Rossby
wave superposed on a uniform zonal current. On the infinite $\beta$-plane, Gill \cite{Gill1974} identified resonant triads as an instability mechanism in the small-amplitude regime.
Mied \cite{Mied1978} formulated the perturbation problem through a Floquet determinant and computed neutral curves and growth rates for a plane Rossby wave. Anderson \cite{Anderson1992FiniteAmplitude} used Floquet normal modes to examine the dependence of instability on the amplitude and orientation of a stationary Rossby wave. For more general
non-parallel flows, Lee and Smith \cite{LeeSmith2003} studied large-scale instability of single-wave and multi-wave Rossby waves in the forced viscous $\beta$-plane equation.

Numerical studies have resolved unstable modes and followed their subsequent evolution in several related flows. Pierrehumbert and Widnall \cite{PierrehumbertWidnall1982} computed subharmonic modes associated with vortex pairing in a spatially periodic shear layer. Connaughton, Nadiga, Nazarenko and Quinn \cite{ConnaughtonEtAl2010} compared reduced models of Rossby-wave modulational instability with direct Fourier simulations of the Charney--Hasegawa--Mima equation and observed the formation of zonal jets for suitable initial waves. Recently, Zhao, Protas and Shvydkoy \cite{ZhaoProtasShvydkoy2024} numerically approximated unstable eigenvalues and eigenfunctions of the two-dimensional Taylor--Green vortex and used the computed eigenfunctions to initialize Euler simulations.

\subsection{Main results and strategy}
We scale space, time, and vorticity by writing
\begin{equation}\label{scaling}
 \mathbf{u}(x,y,t)=\widetilde{\mathbf{u}}(\lambda x,\lambda y,\lambda t),
 \qquad
 \omega(x,y,t)=\lambda\widetilde{\omega}(\lambda x,\lambda y,\lambda t).
\end{equation}
Omitting the tildes, \eqref{Euler-b-vor} becomes
\begin{equation}\label{Euler-b-vor-s}
 \omega_t+\mathbf{u}\cdot\nabla\omega=-\beta\lambda^{-2}u_2
\end{equation}
on
\begin{equation}\label{bdy-tori}
 \Omega_{k,s}=\mathbb T_{2k\pi}\times\mathbb T_{2s\pi}.
\end{equation}
Set $a=\lambda^{-2}$. The scaled steady velocity, vorticity, and streamfunction are
\begin{align}
 \mathbf{u}_{\beta,\lambda}(x,y)
   &=\bigl(\beta(a-\cos y),\,\sin x\bigr),\label{PVvelocity}\\
 \omega_{\beta,\lambda}(x,y)&=\cos x-\beta\sin y,\label{PVequilibria-2}\\
 \psi_{\beta,\lambda}(x,y)&=\cos x+\beta(ay-\sin y).\label{PVstreamfunction}
\end{align}
At $\beta=0$, the steady flow is the periodic Euler shear $(0,\sin x)$. When $\beta>0$ and $\lambda>1$, the steady flow has trapping islands bounded by separatrices. The geometry of these islands enters both the projection estimate and the essential-spectrum argument.

Let $X_{k,s}=\dot L^2(\Omega_{k,s})$ be the real space of mean-zero $L^2$ functions. We take spectra on the complexification $X_{k,s,\C}$ and use the Hermitian extension of the real inner product there. Write $\omega=\omega_{\beta,\lambda}+w$ and let $\phi=(-\Delta)^{-1}w$ be the mean-zero perturbation streamfunction. Since $\omega_{\beta,\lambda}+\beta ay=\psi_{\beta,\lambda}$, we have
\[
 \nabla^\perp\phi\cdot\nabla(\omega_{\beta,\lambda}+\beta ay)
 =-\mathbf u_{\beta,\lambda}\cdot\nabla\phi.
\]
Thus the linearization of \eqref{Euler-b-vor-s} is
\begin{equation}\label{Linearizedquation}
 w_t=\A_{\beta,\lambda}w,\qquad \A_{\beta,\lambda}=J_{\beta,\lambda}L,
\end{equation}
where
\begin{align}
 J_{\beta,\lambda}&=-\mathbf{u}_{\beta,\lambda}\cdot\nabla
   =-\beta(a-\cos y)\partial_x-\sin x\,\partial_y,\label{def:J}\\
 D(J_{\beta,\lambda})&=\{f\in X_{k,s}:
    \mathbf{u}_{\beta,\lambda}\cdot\nabla f\in X_{k,s}
    \text{ distributionally}\},\label{Domain:J}\\
 \K&=(-\Delta)^{-1},\qquad L=I-\K.\label{def:L}
\end{align}
The inverse Laplacian is defined on $X_{k,s}$. The operator $J_{\beta,\lambda}$ is skew-adjoint on its maximal domain and $L$ is bounded and self-adjoint. By Lemma~\ref{spectral-location}, $D(\A_{\beta,\lambda})=D(J_{\beta,\lambda})$ and the spectrum of $\A_{\beta,\lambda}$ off $i\R$ consists of isolated eigenvalues of finite algebraic multiplicity.

We call $\A_{\beta,\lambda}$ spectrally unstable if its spectrum meets the open right half-plane. We also consider perturbations of the Hamiltonian system that leave $J$ fixed.
\begin{Definition}
Let $J$ be skew-adjoint and $L$ bounded and self-adjoint on a real Hilbert space $X$. We say that $JL$ is Hamiltonian structurally unstable with respect to perturbations of $L$ if, for every $\varepsilon>0$, there is a bounded self-adjoint $M$ on $X$ with $\|M\|<\varepsilon$ such that $J(L+M)$ has an eigenvalue with positive real part. The domain of the perturbed operator is $\{v\in X:(L+M)v\in D(J)\}$.
\end{Definition}

\Needspace{7\baselineskip}
\begin{Theorem}\label{thm:main}
Let $\beta>0$ and $\lambda>0$.
\begin{enumerate}[label=(\roman*)]
\item If $k=s=1$, then $\sigma(\A_{\beta,\lambda})\subset i\R$.
\item Let $\lambda>1$. If $k\ge2$ and $s\ge1$, then $\A_{\beta,\lambda}$ is either spectrally unstable or Hamiltonian structurally unstable.
\end{enumerate}
\end{Theorem}

The above theorem provides a instability dichotomy where $\beta$ remains to be order $1$. The next theorem provides a definitive instability result for perturbative range of $\beta$ near $0$. It turns out, when the vertical period $s\ge2$, the instability of the limiting shear at $\beta=0$ persists for sufficiently small positive $\beta$.
\begin{Theorem}\label{thm:perturbation}
Fix $\lambda>0$, $k\ge1$ and $s\ge2$. There exists $\beta_0>0$ such that $\A_{\beta,\lambda}$ has an eigenvalue with positive real part for every $0<\beta<\beta_0$.
\end{Theorem}

For Theorem~\ref{thm:main}(i), the Fourier multipliers of $L$ are nonnegative, so the Hamiltonian index formula gives spectral stability. For part~(ii), we restrict the equation to the real Fourier subspace $Y_1$, where $L$ has exactly two negative directions. We project $\sin(x/k)$ onto the orthogonal complement of the transport kernel. A streamline estimate shows that the projected function has negative energy. The symmetry $(x,y)\mapsto(x+\pi,-y)$ gives a second direction. Together the two directions span a plane on which the form is negative definite. This exhausts the negative index and rules out a contribution from the generalized kernel. If there is no unstable eigenvalue, the index formula then gives a nonzero imaginary eigenvalue whose generalized eigenspace contains a vector of nonpositive energy. We prove that the essential spectrum on $Y_1$ is $i\mathbb R$, so this eigenvalue is not isolated. The structural instability criterion of Lin and Zeng
\cite[Theorem~2.6]{lin2022instability} then gives the desired alternative.

For Theorem~\ref{thm:perturbation}, we first apply the index theorem to a single vertical Fourier frequency of the limiting shear. The perturbation of the transport operator involves an $x$-derivative that is absent at $\beta=0$. We therefore prove strong resolvent convergence on a contour surrounding a positive eigenvalue of the limiting operator. The corresponding Riesz projections converge strongly to a nonzero projection, so the contour still encloses an unstable eigenvalue for small $\beta>0$.

\subsection{The role of streamline geometry}
Two features of the streamlines enter the proof of Theorem~\ref{thm:main}(ii). The size of the trapping regions controls the contribution of the transport kernel. The divergence of the periods near a separatrix lets us construct approximate eigenfunctions of the transport operator in $Y_1$ at every nonzero imaginary frequency.

The trapping regions change shape with $\beta$ and $\lambda$, and the streamline average of the test function need not vanish there. We enclose each trapping region in a diamond of fixed size to obtain a uniform bound. For a region symmetric about $x=j\pi$, we write $x=j\pi+t$ before taking the streamline average. Reflection cancels the odd part of the test function, so only the even part needs to be estimated.

For $\lambda>1$, the periods of closed streamlines diverge as the streamlines approach a separatrix. We localize each Weyl sequence in a thin annulus inside a single trapping region. The images of each test function under the symmetry are supported on disjoint trapping regions, so the norm after projection onto $Y_1$ stays bounded away from zero. This gives the entire imaginary axis in the essential spectrum of the restriction to $Y_1$.

This paper is organized as follows. Section~\ref{sec:streamlines} describes the streamline geometry and proves the enclosure and period estimates. Section~\ref{sec:stability} introduces $Y_1$ and proves Theorem~\ref{thm:main}. Section~\ref{sec:perturbation} studies the limit $\beta\to0^+$ and proves Theorem~\ref{thm:perturbation}.

\Needspace{9\baselineskip}
\section{The streamlines of \texorpdfstring{$\mathbf{u}_{\beta,\lambda}$}{the steady flow}}\label{sec:streamlines}
Throughout this section, $\beta>0$ and $u_{\beta,\lambda}$ denotes the velocity in \eqref{PVvelocity}. We first describe the bounded trapping regions in the plane and estimate their size. We then consider the periodic domain $\Omega_{k,s}$. These geometric properties will be used to estimate the streamline projection and to determine the essential spectrum in Section~\ref{sec:stability}.

\subsection{Streamlines in the plane}
The streamlines of $u_{\beta,\lambda}$ are the orbits of the system
\begin{equation}\label{ode}
 \begin{cases}
 \frac{dx}{dt} = \beta(a-\cos y),\\
 \frac{dy}{dt} = \sin x.
 \end{cases}
\end{equation}
This is a Hamiltonian system with Hamiltonian $\psi_{\beta,\lambda}$. Each connected component of a regular level set in the plane is a streamline.

Two symmetries of the streamfunction will be useful. First,
\[\psi_{\beta,\lambda}(j\pi- x,y)=\psi_{\beta,\lambda}(j\pi+x,y) \quad \forall j \in \mathbb{Z}.\]
Thus the reflection across $x=j\pi$ preserves each level set, although it may exchange two connected components. We also have
\[\psi_{\beta,\lambda}(\pm\frac{\pi}{2}+2j\pi-x,-y) = - \psi_{\beta,\lambda}(\pm\frac{\pi}{2}+2j\pi+x,y), \quad \forall j \in \mathbb{Z}.\]
So the reflection through $(\pm\pi/2+2j\pi,0)$ takes a streamline on level $\rho$ to one on level $-\rho$.

\begin{figure}[htbp]
  \centering
  \begin{minipage}[t]{0.315\textwidth}
    \centering
    \includegraphics[width=\linewidth]{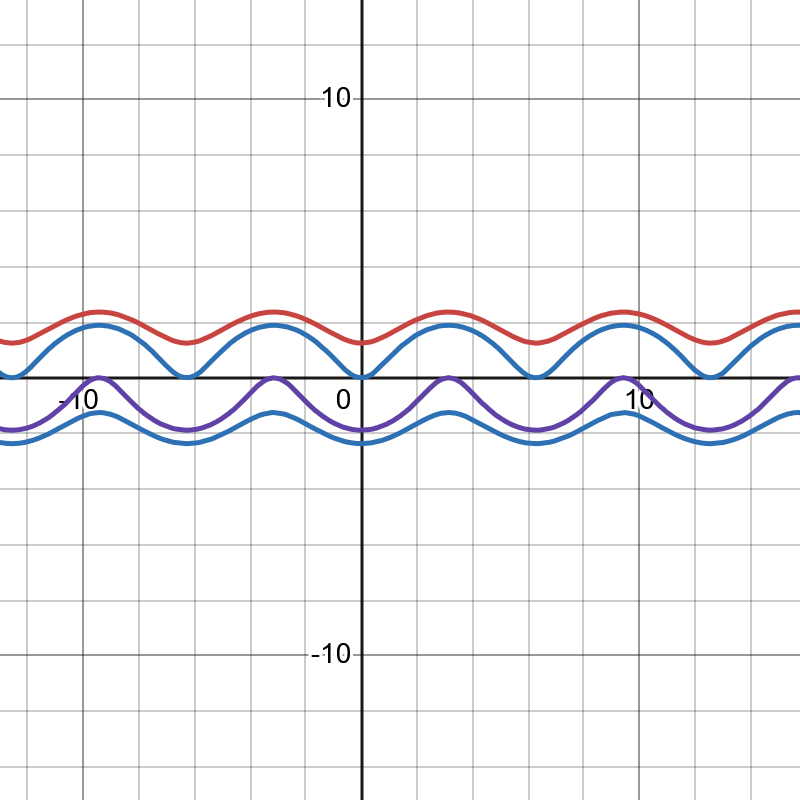}
    \caption{$\beta=1$, $\lambda=0.8$.}\label{fig:streamlines}
  \end{minipage}\hfill%
  \begin{minipage}[t]{0.315\textwidth}
    \centering
    \includegraphics[width=\linewidth]{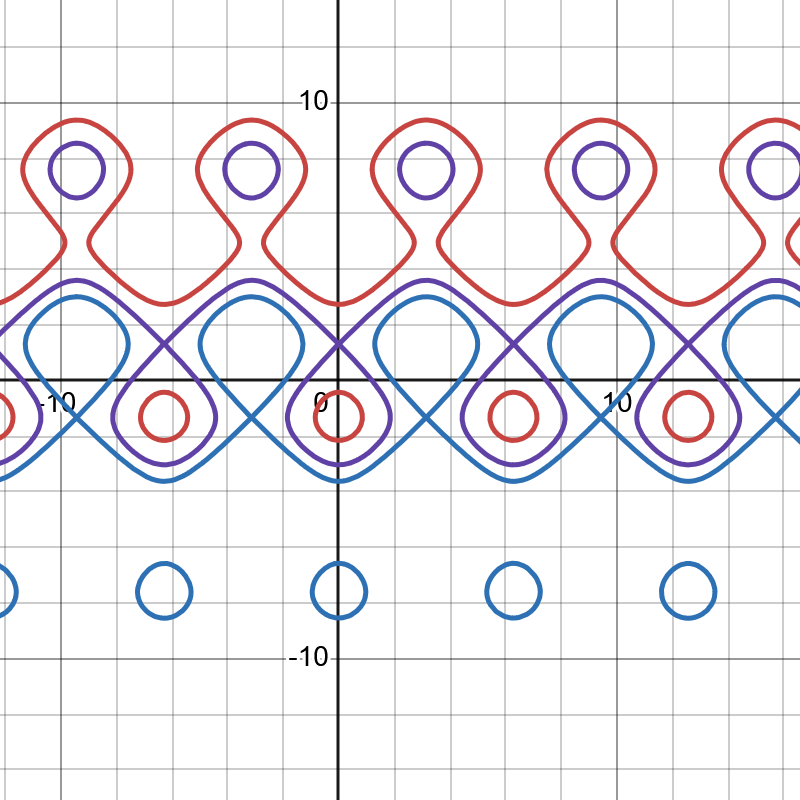}
    \caption{$\beta=1$, $\lambda=2$.}\label{fig:small}
  \end{minipage}\hfill%
  \begin{minipage}[t]{0.315\textwidth}
    \centering
    \includegraphics[width=\linewidth]{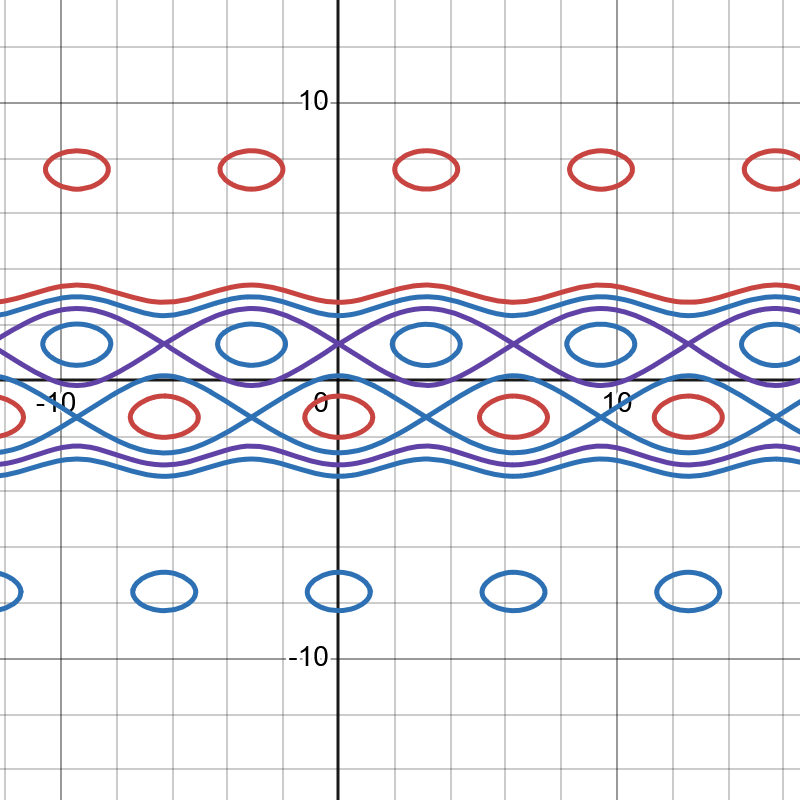}
    \caption{$\beta=2.6$, $\lambda=2$.}\label{fig:large}
  \end{minipage}
\end{figure}

When $0<\lambda\le1$, the planar flow has no nonconstant closed orbit. When $\lambda>1$, closed orbits surround the local extrema of the streamfunction. Figures~\ref{fig:streamlines}--\ref{fig:large} illustrate how the boundaries of the trapping regions change with $\beta$.

We locate the critical points by computing the gradient and Hessian of the streamfunction. We have
\[\nabla \psi_{\beta,\lambda}(x,y) = (-\sin x , \beta(a-\cos y)),\]
\[
H_{\psi_{\beta,\lambda}}(x,y)=
\begin{pmatrix}
  -\cos x & 0 \\
  0 & \beta \sin y
\end{pmatrix}.
\]

A point is critical if and only if $\nabla\psi_{\beta,\lambda}=0$. There are no critical points for $\lambda<1$. At $\lambda=1$, the points $(j\pi,2m\pi)$ are degenerate, but $y-\sin y$ is strictly increasing, so there is still no bounded trapping region. For the rest of this subsection, unless otherwise stated, let $\lambda>1$ and set $\alpha=\arccos a\in(0,\pi/2)$. The local maxima are
\[\{(2k_{1}\pi,2k_{2}\pi- \alpha)\}_{k_{1},k_{2} \in \mathbb{Z}}.\]

The local minima are
\[\{((2k_{1}+1)\pi,2k_{2}\pi+\alpha)\}_{k_{1},k_{2} \in \mathbb{Z}}.\]

The saddle points are
\[\{(2k_{1}\pi, 2k_{2}\pi +\alpha) \}_{k_{1},k_{2} \in \mathbb{Z}} \cup \{((2k_{1}+1)\pi, 2k_{2}\pi -\alpha) \}_{k_{1},k_{2} \in \mathbb{Z}}.\]

We describe the separatrices through the saddle points. Since the velocity is $2\pi$-periodic in both variables, consider $I^2=[-\pi,\pi)\times[-\pi,\pi)$. It contains a local maximum $p_M=(0,-\alpha)$, a local minimum $p_m=(-\pi,\alpha)$ and two saddles $p_1=(0,\alpha)$ and $p_2=(-\pi,-\alpha)$. Write $p_1^{\prime}=(-2\pi,\alpha)$ and $p_2^{\prime}=(\pi,-\alpha)$ for their horizontal translates.

Set
\[
 g(y)=ay-\sin y,\qquad
 c(\lambda)=g(-\alpha)=\sin\alpha-a\alpha>0.
\]
Indeed, $c(\lambda)=\int_0^\alpha(\cos t-a)\,dt$. The level through $p_1$ and $p_1'$ is
\begin{equation}\label{clinic-down}
\psi_{\beta,\lambda}(x,y)=\cos x+\beta g(y)=1-\beta c(\lambda),
\end{equation}
and the level through $p_2$ and $p_2'$ is
\begin{equation}\label{clinic-up}
\psi_{\beta,\lambda}(x,y)=\cos x+\beta g(y)=-1+\beta c(\lambda).
\end{equation}

The reflection through $(-\pi/2,0)$ interchanges these levels. They coincide when $\beta c(\lambda)=1$.

\begin{figure}[htbp]
  \centering
  \begin{minipage}[t]{0.48\textwidth}
    \centering
    \includegraphics[width=\linewidth,trim=129bp 245bp 309bp 208bp,clip]{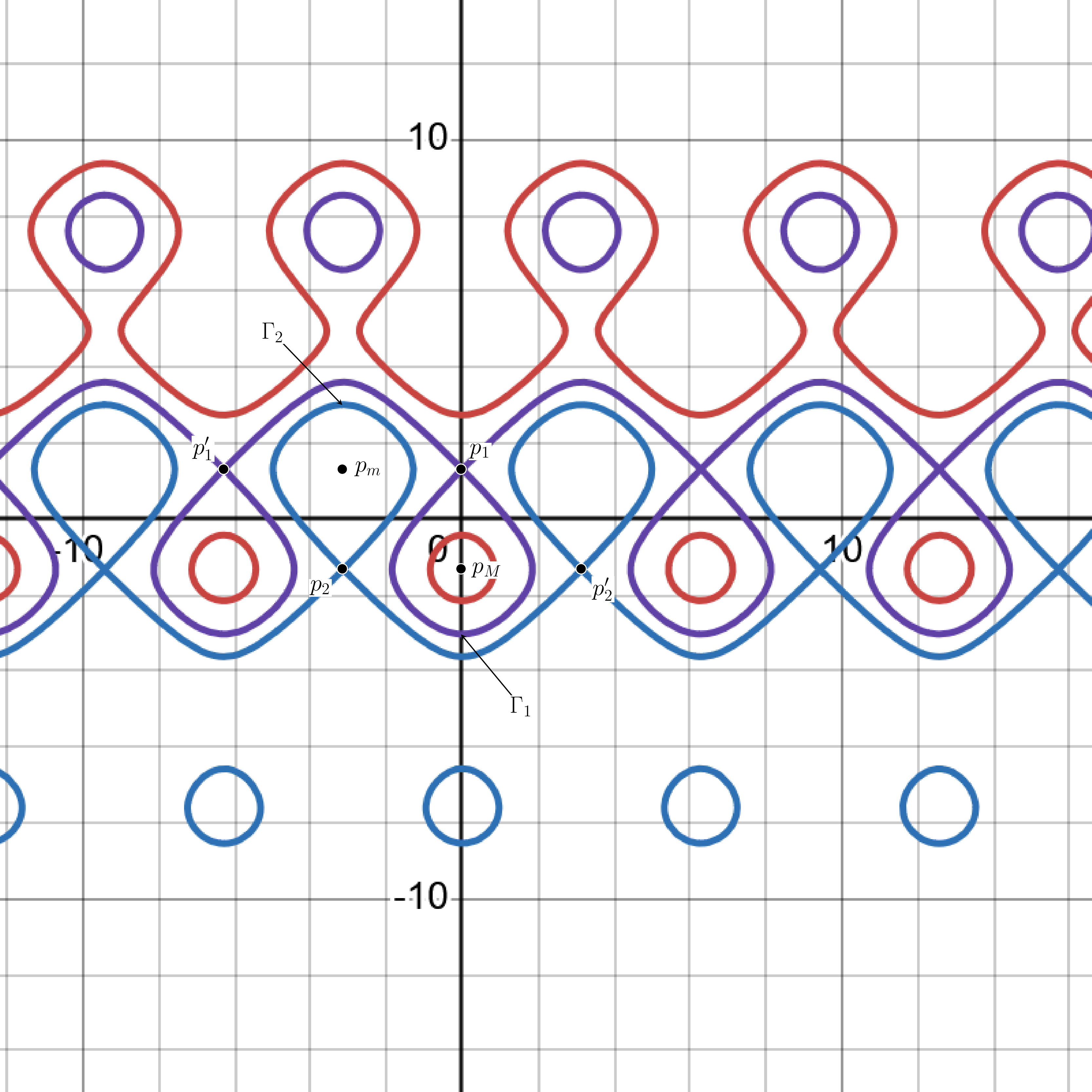}
    \caption{Homoclinic loops for $\beta=1$, $\lambda=2$.}\label{fig:separatrices}
  \end{minipage}\hfill%
  \begin{minipage}[t]{0.48\textwidth}
    \centering
    \includegraphics[width=\linewidth,trim=129bp 245bp 309bp 208bp,clip]{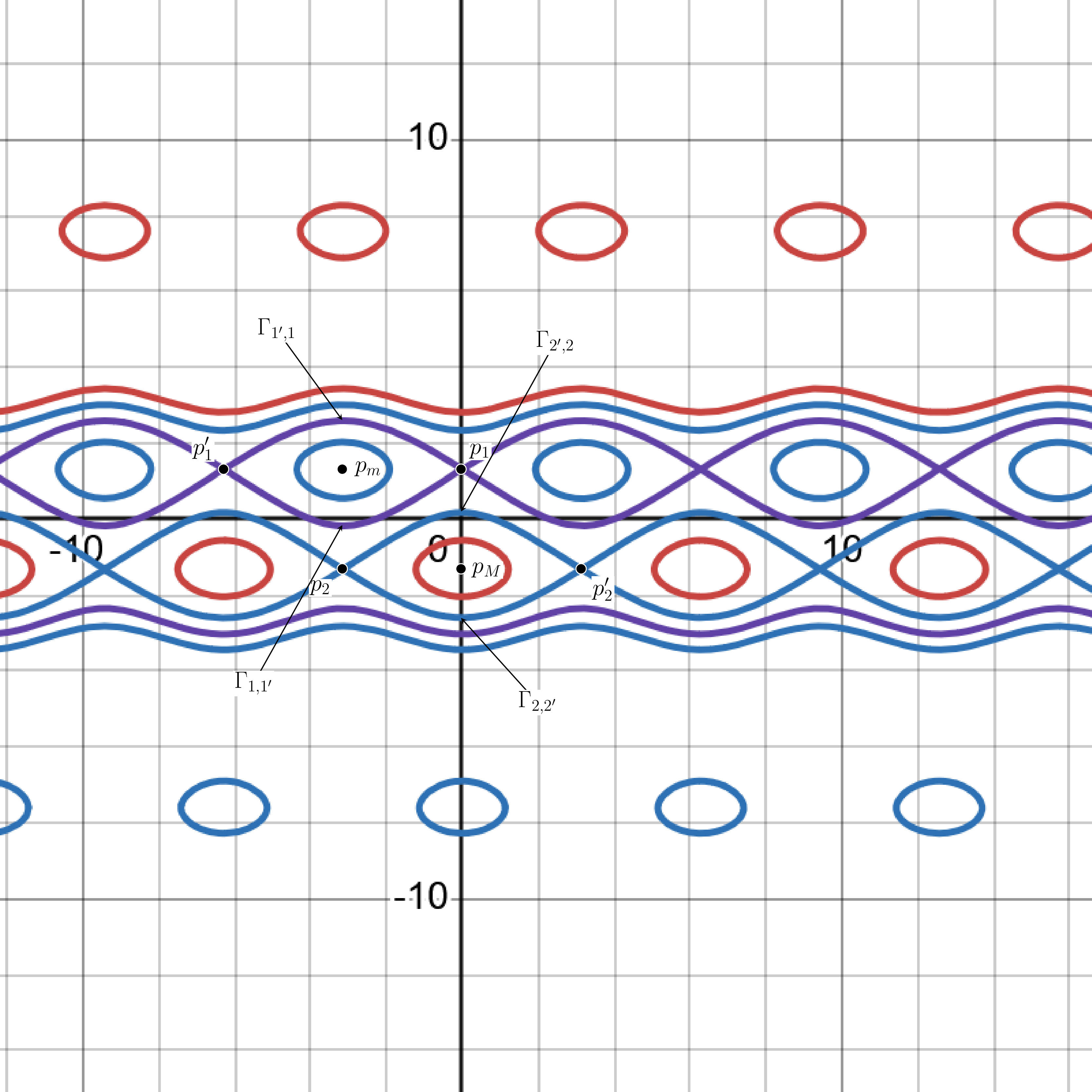}
    \caption{Heteroclinic orbits for $\beta=2.6$, $\lambda=2$.}\label{fig:separatrices-large}
  \end{minipage}
\end{figure}

We write $\Gamma_i$ for a homoclinic orbit based at $p_i$ and $\Gamma_{i,j}$ for a heteroclinic orbit from $p_i$ to $p_j$. Figures~\ref{fig:separatrices} and~\ref{fig:separatrices-large} show the two configurations on either side of the transition.

Let $D_{\beta,\lambda,1}$ and $D_{\beta,\lambda,2}$ be the maximal open regions filled by nested closed orbits around $p_M$ and $p_m$, respectively, with the centers included. We call these regions trapping regions. We also label each region by the saddles on its boundary, as follows.
\[
\begin{array}{c|ccc}
 & \beta c(\lambda)<1 & \beta c(\lambda)=1 & \beta c(\lambda)>1\\ \hline
 D_{\beta,\lambda,1} & D_1 & D_{1,2,2'} & D_{2,2'}\\
 D_{\beta,\lambda,2} & D_2 & D_{1,2,1'} & D_{1,1'}
\end{array}
\]
The following lemma identifies the boundary orbits and shows that each region is largest at the transition.
\begin{Lemma}\label{trappingregions}
For $0<\lambda\le1$, every level set of $\psi_{\beta,\lambda}$ in the plane is the graph of a single-valued function of $x$.

For $\lambda>1$, the two trapping regions are interchanged by the reflection through $(-\pi/2,0)$. Their boundaries consist of the following orbits and their limiting saddles.
\[
\begin{array}{c|cc}
 &\partial D_{\beta,\lambda,1}&\partial D_{\beta,\lambda,2}\\ \hline
 \beta c(\lambda)<1 &\Gamma_1&\Gamma_2\\
 \beta c(\lambda)=1 &\Gamma_{1,2},\ \Gamma_{2,2'},\ \Gamma_{2',1}
 &\Gamma_{1,2},\ \Gamma_{2,1'},\ \Gamma_{1',1}\\
 \beta c(\lambda)>1 &\Gamma_{2,2'},\ \Gamma_{2',2}
 &\Gamma_{1',1},\ \Gamma_{1,1'}
\end{array}
\]
For fixed $\lambda>1$, both regions increase by inclusion up to $\beta=1/c(\lambda)$ and decrease thereafter. In particular,
\[
 D_{\beta,\lambda,1}\subseteq D_{1,2,2'},\qquad
 D_{\beta,\lambda,2}\subseteq D_{1,2,1'}.
\]
\end{Lemma}
\begin{proof}
For $a\ge1$, the function $g(y)=ay-\sin y$ is strictly increasing and maps $\R$ onto $\R$. Thus $y=g^{-1}((\rho-\cos x)/\beta)$ is the unique solution at each $x$.

Suppose $a<1$ and abbreviate $c=c(\lambda)$. We consider the region around $p_M$. On $(\alpha-2\pi,-\alpha)$ the function $g$ increases from $-c-2\pi a$ to $c$, and on $(-\alpha,\alpha)$ it decreases from $c$ to $-c$. In particular, there is a unique $y_0\in(\alpha-2\pi,-\alpha)$ with $g(y_0)=-c$.

If $0<\beta c\le1$, the branches of \eqref{clinic-down} around $p_M$ are
  \begin{equation}\label{rightbranch}
x_+(y)=\arccos\bigl(1-\beta(c+g(y))\bigr),
  \end{equation}
  \begin{equation}\label{leftbranch}
x_-(y)=-\arccos\bigl(1-\beta(c+g(y))\bigr).
  \end{equation}
The condition for these branches to be real is
   \begin{equation}\label{ineq}
-c\le g(y)\le -c+2/\beta.
   \end{equation}

Since $-c+2/\beta\ge c$, this condition holds on $[y_0,\alpha]$. The branches meet at $x=0$ at both endpoints. Their maximum separation occurs at $y=-\alpha$, where $x_+=\arccos(1-2\beta c)$. If $\beta c<1$, the only saddle on the resulting curve is $p_1$. The curve with $p_1$ removed is the homoclinic orbit $\Gamma_1$. If $\beta c=1$, the branches also pass through $p_2$ and $p_2'$. Since $\dot y=\sin x$ on the two branches and $\dot x>0$ at $(0,y_0)$, the connections run from $p_1$ to $p_2$, from $p_2$ to $p_2'$, and from $p_2'$ to $p_1$.

For $\beta c>1$, the boundary around $p_M$ lies on \eqref{clinic-up}. Its branches are
   \begin{equation}\label{rightbranch2}
x_+(y)=\arccos\bigl(-1+\beta(c-g(y))\bigr),
   \end{equation}
   \begin{equation}\label{leftbranch2}
x_-(y)=-\arccos\bigl(-1+\beta(c-g(y))\bigr).
   \end{equation}
In $[y_0,\alpha]$ the condition $c-2/\beta\le g(y)\le c$ now selects an interval $[y_b,y_t]$ with $y_b<-\alpha<y_t$ and $g(y_b)=g(y_t)=c-2/\beta$. The branches meet at $x=0$ at both endpoints and pass through $(\pm\pi,-\alpha)$. Since $\dot x>0$ at $(0,y_b)$ and $\dot x<0$ at $(0,y_t)$, the lower and upper connections are $\Gamma_{2,2'}$ and $\Gamma_{2',2}$, respectively.

In each case, the interior contains only one critical point, the maximum $p_M$. The boundary value is $|1-\beta c|$, strictly below $\psi_{\beta,\lambda}(p_M)=1+\beta c$. The regular levels in the interior are nested circles. Indeed, the flow of $\nabla\psi_{\beta,\lambda}/|\nabla\psi_{\beta,\lambda}|^2$ identifies any two such levels, and the levels near $p_M$ are circles by the Morse lemma. The map $R(x,y)=(-\pi-x,-y)$ reverses time, since $u_{\beta,\lambda}(R(x,y))=-DR\,u_{\beta,\lambda}(x,y)$. Applying $R$ and reversing the arrows gives the boundary orbits of the second region.

Finally, for $\beta c\le1$ the argument of the arccosine in \eqref{rightbranch} decreases with $\beta$ at every interior height. For $\beta c\ge1$, the interval $[y_b,y_t]$ shrinks as $\beta$ increases, and the argument in \eqref{rightbranch2} increases at every retained height except $-\alpha$. At $\beta c=1$ the two formulas agree. Since $\arccos$ is decreasing, the asserted inclusions follow.
\end{proof}

We now classify the orbits away from the separatrices and saddles.
\begin{Corollary}\label{trappingregions-all}
Let $\lambda>1$ and $\beta>0$. The bounded trapping regions enclosed by homoclinic or heteroclinic orbits are $D_{\beta,\lambda,1} + (2j_1\pi,2j_2\pi)$ and $D_{\beta,\lambda,2} + (2j_1\pi,2j_2\pi)$, where $j_1,j_2 \in  \mathbb{Z}$. Every orbit of \eqref{ode} away from the separatrices and saddles satisfies one of the following descriptions.

{\rm(i)} An orbit inside the bounded trapping region $D_{\beta,\lambda,1} + (2j_1\pi,2j_2\pi)$ is a closed orbit (or an equilibrium) symmetric about $x=2j_1\pi$.

{\rm(ii)} An orbit inside the bounded trapping region $D_{\beta,\lambda,2} + (2j_1\pi,2j_2\pi)$ is a closed orbit (or an equilibrium) symmetric about $x=(2j_1-1)\pi$.

{\rm(iii)} An orbit outside all bounded trapping regions is a smooth curve that is symmetric about $x=j\pi$ for all $j \in \mathbb{Z}$.
\end{Corollary}
\begin{proof}
Consider a nonconstant orbit disjoint from the separatrices and let $\rho$ be its streamfunction value. Since $\cos x=\rho-\beta g(y)$, the orbit consists of arcs of the following two branches and their horizontal translates by multiples of $2\pi$. The branches are
\begin{equation}\label{rightbranchinside}
  x_+(y)=\arccos\bigl(\rho-\beta g(y)\bigr),
\end{equation}
\begin{equation}\label{leftbranchinside}
  x_-(y)=-\arccos\bigl(\rho-\beta g(y)\bigr).
\end{equation}
Let $(y_-(\rho),y_+(\rho))$ be the interval traversed by one such arc while $-1<\rho-\beta g(y)<1$. Both endpoints are finite since $g(y)=y/\lambda^2-\sin y$. At each endpoint, $g(y)$ equals either $(\rho-1)/\beta$ or $(\rho+1)/\beta$, and $g'(y)\ne0$ because the orbit contains no equilibrium and does not approach a saddle.

Suppose first that both endpoints are at the lower bound $(\rho-1)/\beta$. The two branches meet at $x=0$ at both ends and form a simple closed orbit symmetric about $x=0$. The interval contains exactly one local maximum of $g$. Indeed, if it contained two, the minimum between them would be above the lower bound. Every subsequent local minimum would be higher still, since $g(y+2\pi)=g(y)+2\pi/\lambda^2$, so $g$ could not return to the lower bound at the right endpoint.

After a vertical translation by a multiple of $2\pi$, take this maximum to be at $y=-\alpha$, and let $\rho$ denote the level after translation. The adjacent minimum to the right has value $-c(\lambda)$, and the one to the left is lower. Thus the two roots $y_-(\rho)<-\alpha<y_+(\rho)$ enclose the maximum precisely when
\[
  -c(\lambda)<\frac{\rho-1}{\beta}<c(\lambda)
  <\frac{\rho+1}{\beta}.
\]
Equivalently, $|1-\beta c(\lambda)|<\rho<1+\beta c(\lambda)$. These closed orbits fill $D_{\beta,\lambda,1}$ apart from its center. The upper level is the value at $p_M$, and the lower level is the boundary level identified in Lemma~\ref{trappingregions}. If both endpoints are at the upper bound, the symmetry $(x,y)\mapsto(x+\pi,-y)$ reduces the orbit to the preceding case and gives the family in $D_{\beta,\lambda,2}$. Periodic translations now give {\rm(i)} and {\rm(ii)}, including the equilibria at the centers.

Finally, if the endpoints are at opposite bounds, the right branch joins $x=0$ to $x=\pi$. Reflection across each of these lines continues the same orbit, since the level set is regular at both endpoints. Successive reflections give an unbounded smooth curve symmetric about every line $x=j\pi$. This proves {\rm(iii)}.
\end{proof}

We next enclose the largest trapping region in a diamond. This gives a bound independent of $\beta$ for the projection estimate in Section~\ref{sec:stability}.
\begin{Lemma}\label{enclosure}
Let $\lambda>1$. Then $D_{1/c(\lambda),\lambda,1}=D_{1,2,2'}\subset E$, where
\[
 E=\left\{(x,y)\in\mathbb R^2:
 |x|+|y+\alpha |<\pi\right\}.
\]
\end{Lemma}
\begin{proof}
The left and right boundaries of $D_{1,2,2'}$ are given by
\[
x=\pm b(y)=\pm\arccos\!\left(-\frac{1}{c(\lambda)}
\left(\frac{y}{\lambda^2}-\sin y\right)\right),
\quad y\in[y_0,\alpha ],
\]
where $y_0$ is the root of $g(y)=-c(\lambda)$ in $(\alpha-2\pi,-\alpha)$ introduced in the proof of Lemma~\ref{trappingregions}.

Differentiating on $(y_0,-\alpha)\cup(-\alpha,\alpha)$ gives
\[
b'(y)=\frac{\frac{1}{\lambda^2}-\cos y}{\sqrt{c(\lambda)^2-g(y)^2}}.
\]
To compare the slope with the slopes of the sides of $E$, observe that
\[
\frac{d}{dy}\left((g'(y))^2+g(y)^2-c(\lambda)^2\right)
=\frac{2yg'(y)}{\lambda^2} .
\]
On $(y_0,-\alpha)$, $y<0$ and $g'(y)>0$, so the expression in parentheses decreases to zero at $y=-\alpha$. Thus $(g'(y))^2>c(\lambda)^2-g(y)^2$ there, which gives $b'(y)>1$.
Since $b(-\alpha)=\pi$, the graph lies to the left of the line $x-y=\pi+\alpha$ on this interval.

Next, $g'(y)<0$ on $(-\alpha,\alpha)$. To show that $b'(y)<-1$ there, it suffices to prove the same squared inequality. On $(-\alpha,0)$, the derivative above is positive, so the expression in parentheses increases from zero. Since $g$ is odd and $g'$ is even, the inequality also holds on
$[0,\alpha)$. It follows that the graph lies to the left of the line $x+y=\pi-\alpha$ on this side. Reflecting these bounds across the $y$-axis gives $D_{1,2,2'}\subset E$.
\end{proof}

\subsection{Streamlines on the torus \texorpdfstring{$\Omega_{k,s}$}{Omega(k,s)}}
We now regard $\Omega_{k,s}=\mathbb T_{2k\pi}\times\mathbb T_{2s\pi}$ as a torus. To describe its streamlines, we lift the vertical coordinate and use the covering cylinder $\mathbb T_{2k\pi}\times\mathbb R$. The streamfunction $\psi_{\beta,\lambda}$ is single-valued on this cylinder, whereas
\[
 \psi_{\beta,\lambda}(x,y+2s\pi)=\psi_{\beta,\lambda}(x,y)+\frac{2s\pi\beta}{\lambda^2}.
\]
For a planar set $D$, we use $D\cap\Omega_{k,s}$ to denote its image under the quotient map. This convention includes any part of $D$ that crosses the boundary of a fundamental rectangle.

\begin{Lemma}\label{periodic-streamlines}
Let $\beta>0$ and $\lambda>0$. Except for a set of area zero, every streamline on $\Omega_{k,s}$ is a regular periodic orbit. A contractible orbit lifts to a closed planar orbit. A noncontractible orbit lifts to an unbounded planar curve and closes after traversing $k$ successive horizontal periods. Each regular closed level component on $\mathbb T_{2k\pi}\times\mathbb R$ projects injectively to the torus.
\end{Lemma}
\begin{proof}
On the level $\psi_{\beta,\lambda}=\rho$,
\[
 |y|\le\frac{\lambda^2}{\beta}(|\rho|+1+\beta).
\]
Thus $\psi_{\beta,\lambda}$ is proper on the cylinder, and every connected component of a regular level is a circle. Two points of this level differing by $(0,2s\pi m)$ have streamfunction values differing by $2s\pi\beta m/\lambda^2$. Hence $m=0$, proving injectivity. Corollary~\ref{trappingregions-all} gives the two types when $\lambda>1$. When $0<\lambda\le1$, the strict monotonicity of $g$ gives only the noncontractible type. The vector field is horizontally $2\pi$-periodic, so each translated segment has the same travel time. There are only finitely many critical points modulo the periods. Each lifted critical level meets any horizontal line in finitely many points on the cylinder, so it has area zero by Fubini's theorem. The projections of these countably many levels also have area zero.
\end{proof}

\begin{Corollary}\label{numbersoftrappingregions}
For $\beta>0$ and $\lambda>1$, there are exactly $2ks$ trapping regions on $\Omega_{k,s}$, with pairwise disjoint interiors. On $\Omega_{k,1}$, they are the $2k$ distinct images of $D_{\beta,\lambda,1}$ under repeated application of $(x,y)\mapsto(x+\pi,-y)$.
\end{Corollary}
\begin{proof}
Corollary~\ref{trappingregions-all} associates one trapping region with each maximum and minimum. The planar interiors are disjoint by the classification of regular orbits. A nontrivial period translation sends each bounded region to a distinct one, so the quotient is injective on each interior. There are $ks$ maxima and $ks$ minima on $\Omega_{k,s}$. The stated map exchanges maxima and minima, and its square is translation by $(2\pi,0)$. Its first $2k$ images therefore give all trapping regions on $\Omega_{k,1}$.
\end{proof}

The next lemma supplies the long periods needed in Proposition~\ref{ess-coverage}.
\begin{Lemma}\label{period-divergence}
Let $\beta>0$ and $\lambda>1$. The periods of regular closed streamlines in each trapping region vary continuously with the level $\rho$ and tend to infinity as the level approaches the boundary level. In particular, their range contains every sufficiently large positive number.
\end{Lemma}
\begin{proof}
It suffices to consider a regular closed orbit in $D_{\beta,\lambda,1}$ on the level $\psi_{\beta,\lambda}=\rho$, where
\[
 |1-\beta c(\lambda)|<\rho<1+\beta c(\lambda).
\]
The lower endpoint is the larger of the two saddle values in \eqref{clinic-down} and \eqref{clinic-up}. Let $y_-(\rho)<-\alpha<y_+(\rho)$ be the endpoints of the branches \eqref{rightbranchinside} and \eqref{leftbranchinside}. Along the right branch, \eqref{ode} gives
\[
\frac{dt}{dy} =\frac{1}{\sin x} = \frac{1}{\sqrt{1-\cos^2 x}} = \frac{1}{\sqrt{1-(\rho-\beta g(y))^2}},
\]
so the period is given by
\begin{equation}\label{island-period-integral}
 T(\rho) =2\int_{y_-(\rho)}^{y_+(\rho)}\frac{dy}{\sqrt{1-(\rho-\beta g(y))^2}}.
\end{equation}
Both endpoints are simple roots of $1-(\rho-\beta g(y))^2$. They depend smoothly on $\rho$ in this open interval. Factoring out $(y-y_-)(y_+-y)$ leaves a smooth, strictly positive factor up to both endpoints. The substitution $y=y_-+(y_+-y_-)\sin^2 t$, $0\le t\le\pi/2$, then gives smooth dependence of $T$ on $\rho$.

If $\beta\ge1/c(\lambda)$, write $\rho=-1+\beta c(\lambda)+\varepsilon$. Let $z=y+\alpha$. Taylor expansion near $z=0$ gives
\[
 \rho-\beta g(y)=-1+\varepsilon+\frac{\beta\sqrt{1-1/\lambda^4}}{2}z^2+O(z^3).
\]
It follows that
\[
1-(\rho-\beta g(y))^2 = 2\varepsilon+\beta \sqrt{1-1/\lambda^4} z^2 +O(z^3)+O\big((\varepsilon+z^2)^2\big).
\]
For fixed sufficiently small $r>0$, the interval $[-\alpha-r,-\alpha+r]$ lies between the turning points for all sufficiently small $\varepsilon>0$. On $|z|\le r$ we therefore have, with $C$ independent of $\varepsilon$,
\[
0< 1-(\rho-\beta g(y))^2 \leq C(\varepsilon+z^2).
\]
It follows that
\[
 T(\rho)\ge \int_{-r}^{r}\frac{dz}{\sqrt{C(\varepsilon+z^2)}}\longrightarrow\infty, \quad \text{as}\; \varepsilon \rightarrow 0.
\]
For $\beta<1/c(\lambda)$, we write $\rho=1-\beta c(\lambda)+\varepsilon$ and $z=\alpha-y$. Then Taylor expansion near $z=0$ gives
\[
 \rho-\beta g(y)=1+\varepsilon-\frac{\beta \sqrt{1-1/\lambda^4}}{2}z^2+O(z^3).
\]
Set $z_\varepsilon=\alpha-y_+(\rho)>0$. The monotonicity of $g$ on $(-\alpha,\alpha)$ gives $z_\varepsilon\to0$ as $\varepsilon\downarrow0$. Substituting $\rho-\beta g(\alpha-z_\varepsilon)=1$ into the expansion yields
\[
\varepsilon
=
\frac{\beta \sqrt{1-1/\lambda^4}}{2}z_\varepsilon^2
+O(z_\varepsilon^3).
\]
Consequently,
\[
z_\varepsilon^2
=\frac{2\varepsilon}{\beta \sqrt{1-1/\lambda^4}}(1+o(1)).
\]
In particular, there exists $C\geq 1$ such that $C^{-1}\sqrt\varepsilon\leq z_\varepsilon\leq C\sqrt\varepsilon$ for sufficiently small $\varepsilon>0$.

Fix $C_0>C$ and choose $r>0$ small. For all sufficiently small $\varepsilon>0$, the interval $[\alpha-r,\alpha-C_0\sqrt\varepsilon]$ lies strictly between the turning points. The expansion gives $1-(\rho-\beta g(y))^2\le Cz^2$ there, after increasing the constant in this last bound if necessary. Thus
\[
 T(\rho)\geq  \frac{2}{\sqrt C}\int_{C_0\sqrt\varepsilon}^{r}\frac{dz}{z} \longrightarrow\infty, \quad \text{as}\; \varepsilon \rightarrow 0.
\]
The period range now follows from continuity. The symmetries and translations in Corollary~\ref{trappingregions-all} preserve periods, so the conclusion holds in every trapping region.

\end{proof}

\Needspace{7\baselineskip}
\section{Stability on the periodic domain \texorpdfstring{$\Omega_{k,s}$}{Omega(k,s)}}\label{sec:stability}
We first verify the hypotheses of the Hamiltonian index theorem and prove spectral stability under co-periodic perturbations. We then turn to the case $k\ge2$.

\subsection{Hamiltonian formulation of the linearized equation}
We identify the real Hilbert space $X_{k,s}$ with its dual. Its real Fourier representation is
\[
 X_{k,s}=\overline{\operatorname{span}}_{\mathbb{R}}^{L^2}
 \left\{\cos\left(\frac{mx}{k}+\frac{ny}{s}\right),
 \sin\left(\frac{mx}{k}+\frac{ny}{s}\right):
 (m,n)\in\mathbb Z^2\setminus\{(0,0)\}\right\}.
\]
The Fourier multipliers of $L$ are
\begin{equation}\label{spec:L}
 \ell_{m,n}=1-\frac1{m^2/k^2+n^2/s^2},
 \qquad (m,n)\in\mathbb Z^2\setminus\{(0,0)\}.
\end{equation}
The spectrum of $L$ is the closure of the set of these multipliers. In particular, $L$ is bounded and self-adjoint, has finite negative index, and has finite-dimensional kernel. Its positive multipliers are bounded away from zero, since $\ell_{m,n}\to1$ as $m^2+n^2\to\infty$.

The next lemma verifies skew-adjointness on the maximal domain. Lemma~\ref{spectral-location} then locates the spectrum off the imaginary axis.
\begin{Lemma}\label{J}
For every $\beta\ge0$ and $\lambda>0$, the operator $J_{\beta,\lambda}$ with domain \eqref{Domain:J} is densely defined, closed, and skew-adjoint on $X_{k,s}$.
\end{Lemma}
\begin{proof}
Write $J=J_{\beta,\lambda}$ and $u=u_{\beta,\lambda}$. For $\omega\in D(J)$ let $\omega^\varepsilon=\omega*\eta_\varepsilon$, where $\eta_\varepsilon$ is a standard periodic mollifier. We claim that $\omega^\varepsilon\to\omega$ in the graph norm of $J$. Indeed, incompressibility gives
\[
 u\cdot\nabla\omega^\varepsilon-(u\cdot\nabla\omega)*\eta_\varepsilon
 =\int (u(x)-u(x-h))\cdot\nabla\eta_\varepsilon(h)\,\omega(x-h)\,dh,
\]
where $x$ denotes the spatial variable in this identity. Hence
\[
 \|u\cdot\nabla\omega^\varepsilon-(u\cdot\nabla\omega)*\eta_\varepsilon\|_2
 \le \|\nabla u\|_\infty\|\omega\|_2\int |h|\,|\nabla\eta_\varepsilon(h)|\,dh.
\]
The integral on the right is independent of $\varepsilon$. For smooth $\omega$, the commutator tends to zero in $L^2$. The uniform bound and density give the same convergence for every $\omega\in L^2$. Since $(u\cdot\nabla\omega)*\eta_\varepsilon\to u\cdot\nabla\omega$ in $L^2$ for $\omega\in D(J)$, the claim follows.

The smooth mean-zero functions are dense in $X_{k,s}$. Integration by parts on these functions and graph norm approximation give $J\subseteq-J^*$. Conversely, if $v\in D(J^*)$, testing against smooth mean-zero functions shows that $u\cdot\nabla v=J^*v$ distributionally. Both sides have zero mean, so the identity also holds for arbitrary smooth tests. Thus $v\in D(J)$ and $J^*=-J$. In particular, $J$ is closed.
\end{proof}

The following compact perturbation argument locates the essential spectrum. It will also be used in Section~\ref{sec:perturbation}.

\begin{Lemma}\label{spectral-location}
For every $\beta\ge0$ and $\lambda>0$, the Fredholm essential spectrum of $\A_{\beta,\lambda}$ is contained in $i\R$. Every spectral point outside $i\R$ is an isolated eigenvalue of finite algebraic multiplicity.
\end{Lemma}
\begin{proof}
Write $J=J_{\beta,\lambda}$. Since $\K$ maps $X_{k,s}$ into $H^2\cap X_{k,s}\subset D(J)$, we have
\begin{equation}\label{compact-perturbation}
 \A_{\beta,\lambda}=J-J\K,\qquad D(\A_{\beta,\lambda})=D(J).
\end{equation}
The operator $J\K$ maps $X_{k,s}$ boundedly into $H^1$ and is compact on $X_{k,s}$. Compact perturbations preserve the Fredholm essential spectrum, and $J$ is skew-adjoint. For $\Rea z\ne0$, factor $z-\A_{\beta,\lambda}=(I+J\K(z-J)^{-1})(z-J)$. The first factor is an analytic compact perturbation of the identity and is invertible for $|\Rea z|>\|J\K\|$. The analytic Fredholm theorem on each half-plane gives the stated discreteness.

\end{proof}

We use the finite-dimensional-kernel case of the Hamiltonian index theorem \cite[Theorem~2.3 and Remark~2.3]{lin2022instability}.
\begin{Theorem}\label{indice-thm}
Let $X$ be a real Hilbert space, identified with its dual. Suppose that $J$ is densely defined and skew-adjoint, and that $L$ is bounded and self-adjoint. Assume that $X$ admits a decomposition into closed subspaces
\[
 X=X_-\oplus\ker L\oplus X_+,\qquad
 \dim X_-=n^-(L)<\infty,\qquad \dim\ker L<\infty,
\]
where $n^-(L)$ is the maximal dimension of a subspace on which the form of $L$ is negative definite. Suppose that, for some $\delta>0$,
\[
 \langle Lv,v\rangle<0\quad (0\ne v\in X_-),\qquad
 \langle Lv,v\rangle\ge\delta\|v\|^2\quad (v\in X_+).
\]
Then the eigenvalues of $JL$ are symmetric about both coordinate axes, and
\begin{align}\label{index-formula}
k_r + 2k_c+2k_i^{\leq0}+k_0^{\leq0} = n^-(L),
\end{align}
where $k_r$ and $k_c$ count the eigenvalues on the positive real axis and in the open first quadrant, respectively, with algebraic multiplicity. For a subspace $E$, let $n^{\le0}(L|_E)$ denote the maximal dimension of a subspace of $E$ on which the form is nonpositive. With $E_z=\bigcup_{m\ge1}\ker(JL-zI)^m$ in the complexified space, the remaining indices are
\[
 k_i^{\le0}=\sum_{\mu>0} n^{\le0}(L|_{E_{i\mu}}),\qquad
 k_0^{\le0}=n^{\le0}(L|_{E_0/\ker L}),
\]
where the last expression uses the form induced on the quotient.
\end{Theorem}

\begin{proof}[Proof of Theorem~\ref{thm:main}(i)]
When $k=s=1$, \eqref{spec:L} gives $L\ge0$. Lemma~\ref{J} and the multiplier bounds verify the hypotheses of Theorem~\ref{indice-thm}. Thus $k_r=k_c=0$ by \eqref{index-formula}. Eigenvalue symmetry excludes eigenvalues in either open half-plane. By Lemma~\ref{spectral-location}, this excludes all spectrum off $i\R$.
\end{proof}

\subsection{Instability under multi-periodic perturbations}
For multi-periodic perturbations, $L$ has negative directions. We restrict to a common invariant subspace $Y_1$ of $J_{\beta,\lambda}$ and $L$. On this space $L$ has trivial kernel and exactly two negative directions. A streamline projection estimate will exclude the zero-frequency contribution to the index formula.

Throughout this subsection, let $\beta>0$, $\lambda>1$, $k\ge2$, $s\ge1$, and write $J=J_{\beta,\lambda}$ and $\A=\A_{\beta,\lambda}$. Define
\begin{equation}\label{def:Y}
\begin{aligned}
 Y_1=\overline{\operatorname{span}}_{\mathbb R}^{L^2(\Omega_{k,s})}\Bigl(
 &\left\{\cos(mx/k)\cos(ny),\,\sin(mx/k)\cos(ny):
 \begin{array}{l}m,n\ge0,\\m\equiv\pm1\pmod{2k}\end{array}\right\}\\
 {}\cup{}&\left\{\cos(mx/k)\sin(ny),\,\sin(mx/k)\sin(ny):
 \begin{array}{l}m\ge0,\ n\ge1,\\m\equiv k\pm1\pmod{2k}\end{array}\right\}\Bigr),
\end{aligned}
\end{equation}
where $m,n$ are integers. All functions in $Y_1$ have zero mean and vertical period $2\pi$. The next lemma verifies reduction to this space.

\begin{Lemma}\label{lem:blocks}
The space $Y_1$ reduces $J$, $L$, and $\A$. In particular, $J_1=J|_{D(J)\cap Y_1}$ is skew-adjoint on $Y_1$. For $L_1=L|_{Y_1}$,
\begin{equation}\label{block-indices}
 n^-(L_1)=2,\qquad \ker L_1=\{0\},
\end{equation}
and its negative space is $\operatorname{span}_{\mathbb R}\{\cos(x/k),\sin(x/k)\}$. On its orthogonal complement in $Y_1$,
\begin{equation}\label{block-positive-gap}
 \langle L_1f,f\rangle\ge\frac1{k^2+1}\|f\|_2^2.
\end{equation}
\end{Lemma}
\begin{proof}
Define $Sf(x,y)=f(x+\pi,-y)$. Direct differentiation gives $SJ=JS$ on $D(J)$, and $SL=LS$. The operator $S$ is orthogonal on the real space, $S^{2k}=I$, and
\[
 S(e^{imx/k}\cos ny)=e^{im\pi/k}e^{imx/k}\cos ny,\qquad
 S(e^{imx/k}\sin ny)=-e^{im\pi/k}e^{imx/k}\sin ny.
\]
Among functions with vertical period $2\pi$, the complexification of $Y_1$ is the sum of the two eigenspaces of $S$ with eigenvalues $e^{\pm i\pi/k}$. Its orthogonal projection from $X_{k,s}$ is
\begin{equation}\label{block-projection}
 (\Pi_1f)(x,y)=\frac1{ks}\sum_{\ell=0}^{2k-1}\sum_{r=0}^{s-1}
 \cos\frac{\ell\pi}{k}\,f(x+\ell\pi,(-1)^\ell y+2r\pi).
\end{equation}
Each summand preserves $D(J)$ and commutes with $J$ and $L$. Therefore, $\Pi_1$ commutes with these operators on their domains. This proves reduction and skew-adjointness of $J_1$.

The multiplier of $L$ at frequency $(m/k,n)$ is $1-((m/k)^2+n^2)^{-1}$. The only negative modes in \eqref{def:Y} have $n=0$ and $m=1$, with multiplier $1-k^2$. For $n\ge1$, every listed frequency has squared length at least $1+k^{-2}$. For $n=0$, after removing $m=1$, the smallest horizontal frequency is $2-k^{-1}$, whose square is also at least $1+k^{-2}$. This proves \eqref{block-indices} and \eqref{block-positive-gap}.
\end{proof}

Write $\A_1=J_1L_1$ on $Y_1$. To apply the structural instability theorem on this space, we first prove that the essential spectrum of the restriction covers the imaginary axis. For the relation between streamline periods and the essential spectrum of the Euler operator, see \cite{Cox2014}.

\begin{Proposition}\label{ess-coverage}
If $\beta>0$ and $\lambda>1$, then
\begin{equation}\label{essential-line}
 \sigma_{\ess}(J_1)=\sigma_{\ess}(\A_1)=i\mathbb R.
\end{equation}
The same equalities hold for $J$ and $\A$ on $X_{k,s}$. Here $\sigma_{\ess}$ denotes the Fredholm essential spectrum.
\end{Proposition}
\begin{proof}
On the punctured trapping region $D_{\beta,\lambda,1}\setminus\{p_M\}$, choose the point $(0,y_-(\rho))$ as the time origin on each orbit. This is a smooth transverse section since $g'(y_-(\rho))>0$. With $t$ denoting the travel time from this section modulo $T(\rho)$, introduce the coordinates
\begin{equation}\label{polarcoordinates}
  \begin{cases}
  \rho= \psi_{\beta,\lambda}(x,y),\quad 0 \leq \theta < 2\pi, \\
  \theta = \frac{2\pi}{T(\rho)} t,\quad |1-\beta c(\lambda)|<\rho<1+\beta c(\lambda).
\end{cases}
\end{equation}
Here $T(\rho)$ is given by \eqref{island-period-integral}.

Since $dt=d\ell/|\nabla\psi_{\beta,\lambda}|$ along an orbit, where $d\ell$ denotes arclength, the coarea formula gives
\begin{equation}\label{flow-coordinates}
 J=-\frac{2\pi}{T(\rho)}\partial_\theta,\qquad
 dx\,dy=\frac{T(\rho)}{2\pi}\,d\rho\,d\theta.
\end{equation}

Fix $\mu\in\R\setminus\{0\}$. We first construct smooth, mean-zero complex functions supported in the image of $D_{\beta,\lambda,1}$ on $\Omega_{k,1}$ such that
\begin{equation}\label{weyl-seed}
 \|v_N\|_{L^2(\Omega_{k,1})}=1,\qquad v_N\rightharpoonup0,\qquad
 \|(J-i\mu)v_N\|_{L^2(\Omega_{k,1})}\longrightarrow0.
\end{equation}
Choose an integer $n$ with the same sign as $\mu$ and with $|n|$ sufficiently large. By Lemma~\ref{period-divergence}, there is a regular level $\rho_*$ with $T(\rho_*)=2\pi n/\mu$. Let $I_N$ be intervals shrinking to $\rho_*$ and take nonzero $\chi_N\in C_c^\infty(I_N)$. Set
\begin{equation}\label{weylsequence}
 v_N=c_N\chi_N(\rho)e^{-in\theta}
\end{equation}
on the annulus and extend it by zero. Choose $c_N$ so that $\|v_N\|_{L^2(\Omega_{k,1})}=1$. Integration in $\theta$ gives zero mean, and
\[
 \|(J-i\mu)v_N\|_{L^2(\Omega_{k,1})}
 \le\sup_{\rho\in I_N}\left|\frac{2\pi n}{T(\rho)}-\mu\right|
 \longrightarrow0.
\]
The supports have area tending to zero, so $v_N\rightharpoonup0$.

Let $f_N$ be the $2\pi$-periodic extension of $s^{-1/2}v_N$ in $y$ to $\Omega_{k,s}$. Then $\|f_N\|_2=1$, $f_N\rightharpoonup0$, and $(J-i\mu)f_N\to0$. Corollary~\ref{numbersoftrappingregions} implies that the supports of $S^\ell f_N$, $0\le\ell\le2k-1$, are pairwise disjoint. Since $f_N$ has vertical period $2\pi$, \eqref{block-projection} gives
\[
 \|\Pi_1f_N\|_2^2
 =\frac1{k^2}\sum_{\ell=0}^{2k-1}\cos^2\frac{\ell\pi}{k}
 =\frac1k.
\]
Thus $g_N=\sqrt{k}\,\Pi_1f_N$ belongs to the complexification of $D(J_1)$ and satisfies
\[
 \|g_N\|_2=1,\qquad g_N\rightharpoonup0,\qquad
 \|(J_1-i\mu)g_N\|_2\le\sqrt{k}\,\|(J-i\mu)f_N\|_2\longrightarrow0.
\]
The Weyl criterion gives $i\mu\in\sigma_{\ess}(J_1)$. The Fredholm essential spectrum is closed, so it also contains zero. Skew-adjointness of $J_1$ gives $\sigma_{\ess}(J_1)\subset i\R$.

Since $\K$ and $J$ preserve $Y_1$, \eqref{compact-perturbation} restricts to
\[
 \A_1=J_1-(J\K)|_{Y_1},\qquad D(\A_1)=D(J_1).
\]
The operator $(J\K)|_{Y_1}$ is bounded and compact, so invariance of the Fredholm essential spectrum proves \eqref{essential-line}. The same sequences $g_N$ are singular sequences on $X_{k,s}$. Skew-adjointness of $J$ and \eqref{compact-perturbation} give the reverse inclusion on the full space as well.
\end{proof}

We next exclude the zero-frequency contribution on $Y_1$. Let $P_0$ be the orthogonal projection of $Y_1$ onto $\ker J_1$, and set $P=I-P_0$. For $\psi\in H^1(\Omega_{k,s})\cap Y_1$, define
\begin{equation}\label{def:q-projection}
 q(\psi)=\|\nabla\psi\|_2^2-\|P\psi\|_2^2
 =\|\nabla\psi\|_2^2-\|\psi\|_2^2+\|P_0\psi\|_2^2.
\end{equation}
We take $(\ker J_1)^\perp$ within $Y_1$. The following identities, obtained by completing the square, connect $q$ with the energy form on this space.

\Needspace{6\baselineskip}
\begin{Lemma}\label{negative-transfer-general}
The quadratic form $q$ on $H^1(\Omega_{k,s})\cap Y_1$ and the energy form $\langle L_1\cdot,\cdot\rangle$ on $(\ker J_1)^\perp$ have the same negative index.
\end{Lemma}
\begin{proof}
For $\psi\in H^1\cap Y_1$, put $w=P\psi$. Since $\langle\psi,w\rangle=\|w\|_2^2$, integration by parts gives
\begin{equation}\label{square-transfer-general}
 q(\psi)=\langle L_1w,w\rangle+\|\nabla(\psi-\K w)\|_2^2.
\end{equation}
Conversely, for $w\in(\ker J_1)^\perp$,
\[
 \langle L_1w,w\rangle=\|w-P\K w\|_2^2+q(\K w).
\]
Both $P$ and $\K$ preserve $Y_1$. The two identities show that $\psi\mapsto P\psi$ and $w\mapsto\K w$ map negative subspaces injectively to negative subspaces for the other form. Their negative indices are therefore equal.
\end{proof}

The symmetry $S$ produces a second negative direction in $Y_1$ from a single test function. These two directions exhaust the negative index of $L_1$ and force positivity on $\ker\A_1$.
\begin{Lemma}\label{zero-index-general}
If $q(\psi)<0$ for some $\psi\in H^1\cap Y_1$, then $L_1$ is uniformly positive on $\ker\A_1$. The generalized kernel of $\A_1$ equals its kernel, and its zero-frequency index $k_{0,1}^{\le0}$ vanishes. Here the final subscript $1$ denotes restriction to $Y_1$.
\end{Lemma}
\begin{proof}
On the real space $Y_1$, define
\[
 C_1=\frac{S-\cos(\pi/k)I}{\sin(\pi/k)}.
\]
The Fourier description gives $S^2-2\cos(\pi/k)S+I=0$ on $Y_1$. Since $S^*=S^{-1}$,
\[
 C_1^2=-I,\qquad C_1^*=-C_1,\qquad C_1^*C_1=I.
\]
Moreover, $C_1$ commutes with $J_1$, $L_1$, and $P$. Set $w=P\psi$. By \eqref{square-transfer-general}, $\langle L_1w,w\rangle<0$, and
\[
 \langle L_1w,C_1w\rangle=0,\qquad
 \langle L_1C_1w,C_1w\rangle=\langle L_1w,w\rangle.
\]
Thus $w,C_1w$ span a negative plane contained in $(\ker J_1)^\perp$. Its dimension is $n^-(L_1)=2$.

The form is uniformly positive on the $L_1$-orthogonal complement of this plane. Indeed, the change of variables $v=|L_1|^{1/2}f$ transforms the form into $-\|v_-\|^2+\|v_+\|^2$, with a two-dimensional negative space. The transformed negative plane is a graph $v_+=Tv_-$ with $\|T\|<1$. Its form-orthogonal complement is the graph $v_-=T^*v_+$, on which the form is at least $(1-\|T\|^2)\|v_+\|^2$. Bounded invertibility of $L_1$ gives uniform positivity in the original norm.

If $v\in\ker\A_1$, then $L_1v\in\ker J_1$. Hence $v$ is $L_1$-orthogonal to both $w$ and $C_1w$, proving positivity on $\ker\A_1$. If $\A_1u=v\ne0$ and $\A_1v=0$, then
\[
 \langle L_1v,v\rangle
 =\langle L_1v,J_1L_1u\rangle
 =-\langle J_1L_1v,L_1u\rangle=0,
\]
which is impossible. There are no nontrivial Jordan chains at zero. Since $\ker L_1=\{0\}$, the zero-frequency index vanishes.
\end{proof}

To estimate $P_0\psi$, we first express the projection onto the full transport kernel as a time average \cite{lin2004ideal}. We then restrict this formula to $Y_1$.
\begin{Lemma}\label{projection}
Let $\widehat P$ denote averaging along regular periodic orbits. For $f\in L^2(\Omega_{k,s})$ and almost every such orbit $\Gamma$, set
\begin{equation}\label{projection-pd}
\left.\widehat P f\right|_\Gamma
 =\frac{1}{T_\Gamma}\oint_\Gamma f\,\frac{d\ell}{|\nabla\psi_{\beta,\lambda}|},
 \qquad T_\Gamma=\oint_\Gamma\frac{d\ell}{|\nabla\psi_{\beta,\lambda}|}.
\end{equation}
On $X_{k,s}$, $\widehat P$ is the orthogonal projection onto $\ker J$. In particular, $\widehat P|_{Y_1}=P_0$. For each trapping region $D$ on the torus and every $f\in L^2(\Omega_{k,s})$, we have
\begin{equation}\label{Projectionestimate}
\int_D|\widehat P f|^2\,dx\,dy\le\int_D |f|^2\,dx\,dy.
\end{equation}
\end{Lemma}
\begin{proof}
By Lemma~\ref{periodic-streamlines}, regular periodic orbits cover the torus up to a null set. On the covering cylinder take $0\le\rho<h$, where $h=2s\pi\beta/\lambda^2$. Each regular orbit has exactly one lift to the cylinder with level in this interval. Writing $\Gamma_i(\rho)$ for the projected level components, the coarea formula gives, for any integrable $F$,
\[
 \int_{\Omega_{k,s}} F\,dx\,dy
 =\int_0^h\sum_i\oint_{\Gamma_i(\rho)}F\,dt\,d\rho,
 \qquad dt=\frac{d\ell}{|\nabla\psi_{\beta,\lambda}|}.
\]
Indeed, the strip $0\le\psi_{\beta,\lambda}<h$ is a fundamental domain for vertical translation by $2s\pi$. On each orbit, Cauchy--Schwarz gives
\[
 T_\Gamma\left|\left.\widehat P f\right|_\Gamma\right|^2
 \le\oint_\Gamma |f|^2\,dt.
\]
Integrating over all components gives the $L^2$ contraction. Integrating only over those in $D$ gives \eqref{Projectionestimate}. The same disintegration shows that $\widehat P$ preserves the integral.

For $f\in X_{k,s}$, the average belongs to $\ker J$. In fact, pairing it with $J$ applied to a smooth test function gives zero, since the integral of a time derivative over a period vanishes. Conversely, if $v\in\ker J$, then $\partial_t v=0$ distributionally in each regular flow coordinate chart $(\rho,t)$. Fubini's theorem and a countable covering by such charts show that $v$ is constant almost everywhere on almost every periodic orbit. Thus
\[
 \langle f-\widehat P f,v\rangle
 =\int_0^h\sum_i \overline{v_i(\rho)}
       \oint_{\Gamma_i(\rho)}(f-\widehat P f)\,dt\,d\rho=0,
\]
where $v_i(\rho)$ is the orbitwise value of $v$. This proves the projection formula on $X_{k,s}$.

Finally, Lemma~\ref{lem:blocks} implies that $\Pi_1$ preserves $\ker J$. Since $\Pi_1$ is self-adjoint, it preserves $(\ker J)^\perp$ as well. Hence $\Pi_1\widehat P=\widehat P\Pi_1$ on $X_{k,s}$, and the restriction of $\widehat P$ to $Y_1$ is the orthogonal projection onto $Y_1\cap\ker J=\ker J_1$.
\end{proof}

We now use $\sin(x/k)\in Y_1$ to obtain a negative value of $q$ for every $k\ge2$.

\begin{Lemma}\label{test-universal-negative}
Let $\beta>0$, $\lambda>1$, $k\ge2$, and $s\ge1$. The function $\varphi_k (x,y) = \sin(x/k)$ belongs to $H^1(\Omega_{k,s})\cap Y_1$ and satisfies
\begin{equation}\label{test-universal-bound}
 q(\varphi_k)\le ks\left[\pi^2\left(\frac{2}{k^2}-1\right)+k^2\sin^2\frac\pi k\right]<0.
\end{equation}
\end{Lemma}
\begin{proof}
By \eqref{def:q-projection}, we first compute the two terms independent of $P_0$. Direct integration gives
\begin{equation}\label{test-universal-energy}
 \|\nabla \varphi_k\|_2^2-\|\varphi_k\|_2^2
 =2ks\pi^2\left(\frac{1}{k^2}-1\right) <0.
\end{equation}

By \eqref{projection-pd}, the projection is a time average on each regular orbit. On a noncontractible streamline, reflection about $x=0$ preserves the time measure and changes the sign of $\varphi_k$, so the average vanishes. It remains to sum the contributions of both families of trapping regions in Corollary~\ref{trappingregions-all}, $2ks$ regions in total.

Consider a region whose center has horizontal coordinate $j\pi$. Let $t=x-j\pi$ denote the horizontal displacement from the center. Then

\[
 \varphi_k(j\pi+t,y)=\sin\frac{j\pi}{k}\cos\frac tk
 +\cos\frac{j\pi}{k}\sin\frac tk.
\]
The second term has zero time average by reflection about $x=j\pi$. Apply \eqref{Projectionestimate} to the first term on this region, using its even dependence on $t$. By Lemmas~\ref{trappingregions} and~\ref{enclosure}, both families lie in translates or reflections of the diamond $E$. On a planar lift, the vertical section at $j\pi+t$ has length at most $2(\pi-|t|)$ for $|t|\le\pi$ and is empty otherwise. Thus the contribution of this region to $\|P_0\varphi_k\|_2^2$ is at most
\[
 \sin^2\frac{j\pi}{k}\int_{-\pi}^{\pi}2(\pi-|t|)\cos^2\frac tk\,dt
 =\sin^2\frac{j\pi}{k}\left(\pi^2+k^2\sin^2\frac\pi k\right).
\]
The same bound applies to regions crossing a periodic boundary. There are $s$ regions for each $j=0,\ldots,2k-1$. Since $\sum_{j=0}^{2k-1}\sin^2(j\pi/k)=k$, we obtain
\begin{equation}\label{test-universal-projection}
 \|P_0 \varphi_k\|_2^2\le ks\left(\pi^2+k^2\sin^2\frac\pi k\right).
\end{equation}
Combining \eqref{test-universal-energy} and \eqref{test-universal-projection} gives the first inequality in \eqref{test-universal-bound}. Finally, set $t=\pi/k\in(0,\pi/2]$. The alternating series for $(1-\cos(2t))/2$ gives $\sin^2t\le t^2-t^4/3+2t^6/45$. Since $t^2\le\pi^2/4$, we obtain
\[
 \pi^2\left(\frac{2}{k^2}-1\right)+k^2\sin^2\frac\pi k
 \le t^2\left(2-\frac{\pi^2}{3}+\frac{\pi^4}{90}\right)<0.
\]
\end{proof}

We now combine the negative test with the essential-spectrum result and complete the proof of Theorem~\ref{thm:main}(ii).
\begin{Proposition}\label{complete-dichotomy}
For every $\beta>0$, $\lambda>1$, $k\ge2$, and $s\ge1$, the operator $\A_1$ on $Y_1$ is either spectrally unstable or Hamiltonian structurally unstable. The same alternative holds for $\A$ on $X_{k,s}$. In the structural case, the perturbation of $L$ can be chosen to vanish on $Y_1^\perp$ and on $\ker L$.
\end{Proposition}
\begin{proof}
By Lemma~\ref{lem:blocks}, $J_1$ is skew-adjoint, $L_1$ is boundedly invertible, $n^-(L_1)=2$, and the positive spectral subspace has a positive lower bound. Lemmas~\ref{zero-index-general} and \ref{test-universal-negative} give $k_{0,1}^{\le0}=0$. The index formula \eqref{index-formula} yields
\[
 k_{r,1}+2k_{c,1}+2k_{i,1}^{\le0}=2.
\]
If $\A_1$ has no eigenvalue in the open right half-plane, then $k_{i,1}^{\le0}=1$. Thus, for some $\mu>0$, the generalized eigenspace at $i\mu$ contains a nonzero vector $v$ with $\langle L_1v,v\rangle\le0$. Proposition~\ref{ess-coverage} gives $\sigma_{\ess}(\A_1)=i\mathbb R$, so $i\mu$ is nonisolated in $\sigma(\A_1)$.

Theorem~2.6(2) of \cite{lin2022instability} supplies a bounded real self-adjoint operator $M_1$ of arbitrarily small norm such that $J_1(L_1+M_1)$ has a spectral point in the open right half-plane arbitrarily close to $i\mu$. We may require
\[
 \|M_1\|<\min\left\{\varepsilon,\frac{1}{2\|L_1^{-1}\|}\right\}.
\]
Then $L_1+M_1$ remains invertible with finite negative index and a positive spectral gap. The Hamiltonian spectral decomposition \cite[Theorem 2.1]{lin2022instability} implies that the spectrum of $J_1(L_1+M_1)$ outside $i\mathbb R$ consists of eigenvalues of finite algebraic multiplicity. Thus the perturbed operator has an unstable eigenvalue.

Extend $M_1$ by zero to $Y_1^\perp$, or equivalently set $Mf=M_1(\Pi_1f)$. Reduction to $Y_1$ shows that the unstable eigenvector is also an eigenvector of $J(L+M)$ on its natural domain
\[
 D(J(L+M))=\{f\in X_{k,s}:(L+M)f\in D(J)\}.
\]
Moreover, $\|M\|=\|M_1\|<\varepsilon$, and $M$ vanishes on $\ker L$ because $Y_1\perp\ker L$. If $\A_1$ itself is unstable, its eigenvector is already an unstable eigenvector on $X_{k,s}$. This proves Theorem~\ref{thm:main}(ii).
\end{proof}

Theorem~\ref{thm:main} gives an alternative for every positive $\beta$ when $\lambda>1$. The next section complements this result by proving spectral instability for sufficiently small positive $\beta$ when $s\ge2$.

\section{Spectral instability for small positive \texorpdfstring{$\beta$}{beta}}\label{sec:perturbation}
Fix $\lambda>0$ and $k,s\ge1$. We write $J_0=J_{0,\lambda}=-\sin x\,\partial_y$ and work on $X_{k,s,\C}$. The term $-\beta(a-\cos y)\partial_x$ in $J_{\beta,\lambda}$ changes the transport domain as $\beta$ leaves zero. We first prove a resolvent convergence result that does not require a common domain. We then use $s\ge2$ to find an unstable eigenvalue of $J_0L$.

\begin{Lemma}\label{str-converge}
Let $K$ be a compact subset of $\C\setminus(i\R\cup\sigma(J_0L))$. There exists $\beta_0(K)>0$ such that $K$ lies in the resolvent set of $J_{\beta,\lambda}L$ for $0\le\beta\le\beta_0(K)$. Moreover,
\begin{equation}\label{bd-Jbeta-L}
    \sup\limits_{0\le\beta\le\beta_{0}(K)} \sup\limits_{z \in K} \|(zI-J_{\beta,\lambda}L)^{-1}\| < \infty
  \end{equation}
and $(zI-J_{\beta,\lambda}L)^{-1}$ converges strongly to $(zI-J_{0}L)^{-1}$ for each $z\in K$. More precisely, for every $\omega\in X_{k,s,\C}$,
  \begin{equation}\label{conv-str}
 \lim_{\beta\downarrow0}
 \big\|\big[(zI-J_{\beta,\lambda}L)^{-1}-(zI-J_0L)^{-1}\big]\omega\big\|_2=0.
  \end{equation}
\end{Lemma}
\begin{proof}
For $z\in K$, let $R_\beta(z)=(zI-J_{\beta,\lambda})^{-1}$ and set $A_{\beta,z}=L+zR_\beta(z)\K$. On $D(J_{\beta,\lambda})$ we have
\begin{equation}\label{resolvent1}
  zI -J_{\beta,\lambda}L = (zI-J_{\beta,\lambda})L +z(-\Delta)^{-1} = (zI-J_{\beta,\lambda})A_{\beta,z}.
\end{equation}

Since $A_{\beta,z}-I=(zR_\beta(z)-I)\K$ maps the full space into $D(J_{\beta,\lambda})$, we have $A_{\beta,z}f\in D(J_{\beta,\lambda})$ if and only if $f\in D(J_{\beta,\lambda})$. Thus whenever the bounded operator $A_{\beta,z}$ is invertible, the resolvent is
\begin{equation}\label{resolvent2}
  (zI -J_{\beta,\lambda}L)^{-1} = A_{\beta,z}^{-1} (zI-J_{\beta,\lambda})^{-1}.
\end{equation}

We next show that $R_\beta(z)$ converges strongly to $R_0(z)$, uniformly for $z\in K$. Put $\delta=\min_{z\in K}|\Rea z|>0$, taking $K$ nonempty. Skew-adjointness gives
\begin{equation}\label{bd-Jbeta}
  \|(zI-J_{\beta,\lambda})^{-1}\| \leq \frac{1}{\delta}.
\end{equation}

By Stone's theorem, $J_{\beta,\lambda}$ generates a strongly continuous unitary group \cite{Engel}. In the right half-plane the resolvent is given by
\begin{equation}\label{Laplacetf}
R_\beta(z)\omega=\int_0^\infty e^{-zt}e^{tJ_{\beta,\lambda}}\omega\,dt.
\end{equation}

In the left half-plane the corresponding formula is $-\int_{-\infty}^0 e^{-zt}e^{tJ_{\beta,\lambda}}\omega\,dt$. For smooth mean-zero $\omega$, the function $\omega^\beta(t)=e^{tJ_{\beta,\lambda}}\omega$ solves
\begin{equation}\label{tspeq-beta}
\omega_t^\beta=J_{\beta,\lambda}\omega^\beta=-\beta(a-\cos y)\omega_x^\beta-\sin x\,\omega_y^\beta
\end{equation}
with initial value $\omega^\beta(0)=\omega$.

At $\beta=0$, the equation reduces to
\begin{equation}\label{tspeq-0}
\omega_t^0=-\sin x\,\omega_y^0,
\end{equation}
with the same initial value. Hence
\[\omega^{0}(x,y,t )= \omega(x,y-t \sin x),\]
so
\[\omega^0_x(x,y,t)=\omega_x(x,y-t\sin x)-t\cos x\,\omega_y(x,y-t\sin x).\]
In particular, $\|\omega_x^0(t)\|_2\le \|\omega_x\|_2+|t|\|\omega_y\|_2$ for $t\in\R$.

Subtracting \eqref{tspeq-0} from \eqref{tspeq-beta} gives
\[
 (\partial_t-J_{\beta,\lambda})(\omega^\beta-\omega^0)
    =-\beta(a-\cos y)\omega_x^0,\qquad
 (\omega^\beta-\omega^0)(0)=0.
\]
Duhamel's formula and unitarity yield, for either sign of $t$,
\[
 \|\omega^\beta(t)-\omega^0(t)\|_2
 \le\beta(a+1)\left(|t|\|\omega_x\|_2+\tfrac12t^2\|\omega_y\|_2\right).
\]
Integrating against $e^{-\delta|t|}$ on the appropriate half-line gives
\[
 \sup_{z\in K}\|(R_\beta(z)-R_0(z))\omega\|_2
 \le\beta(a+1)\left(\delta^{-2}\|\omega_x\|_2+
                          \delta^{-3}\|\omega_y\|_2\right).
\]
By density and \eqref{bd-Jbeta}, the left-hand side tends to zero for every $\omega\in X_{k,s,\C}$. Moreover, the estimate extends to $H^1$ data by approximation. Applying it to $\K f$ and using $\|\K f\|_{H^1}\le C\|f\|_2$ gives
\begin{equation}\label{estimate-Abeta}
 \sup_{z\in K}\|A_{\beta,z}-A_{0,z}\|
 \le \sup_{z\in K}|z|\,\sup_{z\in K}\|(R_\beta(z)-R_0(z))\K\|
 \le C_K\beta.
\end{equation}

To prove invertibility at $\beta=0$, write
\begin{equation}\label{Abeta}
  A_{0,z}  = L + z(zI-J_{0})^{-1}(-\Delta)^{-1} = I+ J_{0} (zI-J_{0})^{-1}(-\Delta)^{-1}.
\end{equation}

By \eqref{bd-Jbeta}, the operator
\[J_{0} (zI-J_{0})^{-1} = -I + z(zI-J_{0})^{-1}\]
is bounded. Hence $A_{0,z}$ is Fredholm of index zero. If $A_{0,z}\omega=0$, then $\omega=-(A_{0,z}-I)\omega\in D(J_0)$, since both $\K$ and $(zI-J_0)^{-1}\K$ map into $D(J_0)$. Applying \eqref{resolvent1} gives
\[J_{0}(I-(-\Delta)^{-1})\omega = z\omega.\]

Since $z\notin\sigma(J_0L)$, this implies $\omega=0$. Therefore, $A_{0,z}$ is invertible.

By the resolvent identity, $z\mapsto A_{0,z}$ is norm continuous on $K$. Inversion is continuous on the set of invertible bounded operators, so compactness gives
\begin{equation}\label{estimate-A0}
 M(K)=\sup_{z\in K}\|A_{0,z}^{-1}\|<\infty.
\end{equation}
Choose $\beta_0(K)>0$ so that $M(K)C_K\beta_0(K)\le1/2$. By \eqref{estimate-Abeta} and \eqref{estimate-A0},
\[
 \sup_{z\in K}\|A_{0,z}^{-1}(A_{\beta,z}-A_{0,z})\|\le\tfrac12
 \qquad (0\le\beta\le\beta_0(K)).
\]
The Neumann series gives invertibility of $A_{\beta,z}$ and the uniform bound $\|A_{\beta,z}^{-1}\|\le2M(K)$. Equations \eqref{resolvent2} and \eqref{bd-Jbeta} now imply \eqref{bd-Jbeta-L}. Finally,
\[
 \|A_{\beta,z}^{-1}-A_{0,z}^{-1}\|
 \le 2M(K)^2\|A_{\beta,z}-A_{0,z}\|\longrightarrow0
\]
uniformly on $K$. Combining this with strong convergence of $R_\beta(z)$ in \eqref{resolvent2} proves \eqref{conv-str}.
\end{proof}

\begin{proof}[Proof of Theorem~\ref{thm:perturbation}]
Dullin, Marangell, and Worthington \cite{Worthington2016} studied single-mode Euler equilibria on the square torus. For the rectangular tori considered here, we give a direct argument. Let $\mathcal E$ be the closed real span in $X_{k,s}$ of
\[
 \{\cos(mx)\cos(y/s):m\ge0\}
 \ \cup\ \{\sin(mx)\sin(y/s):m\ge1\},
 \qquad m\in\mathbb Z.
\]
Every element of $\mathcal E$ has the form $f(x)\cos(y/s)+g(x)\sin(y/s)$ with $f$ even, $g$ odd, and both $2\pi$-periodic. Since
\[
 J_0\bigl(f(x)\cos(y/s)+g(x)\sin(y/s)\bigr)
 =\frac{\sin x}{s}\bigl(f(x)\sin(y/s)-g(x)\cos(y/s)\bigr),
\]
$J_0$ maps $\mathcal E$ into itself. Its restriction is bounded, skew-adjoint, and injective, since $\sin x$ vanishes only on a set of measure zero. The operator $L$ also preserves $\mathcal E$ and has multipliers $1-(m^2+s^{-2})^{-1}$. Because $s\ge2$, only the mode $\cos(y/s)$ has negative multiplier, and the others have multipliers at least $1/(1+s^2)$. Thus $L|_{\mathcal E}$ is invertible and $\ker((J_0L)|_{\mathcal E})=\{0\}$. The index formula \eqref{index-formula} reduces to
\[
 k_r+2k_c+2k_i^{\le0}=1,
\]
so $k_r=1$. The resulting positive eigenvalue $z_0$ is also an eigenvalue on the full space.

By Lemma~\ref{spectral-location}, $z_0$ is isolated. Choose a positively oriented circle $C(z_0,\varepsilon)$ about $z_0$ whose closed interior lies in $\{\Rea z\ge z_0/2\}$ and contains no other point of $\sigma(J_0L)$.
The Riesz projection associated with $z_0$ is
\[P_{z_{0}} = \frac{1}{2\pi i}\oint_{C(z_{0},\varepsilon)} (zI-J_{0}L )^{-1} dz.\]

By Lemma~\ref{str-converge}, the circle lies in the resolvent set of $J_{\beta,\lambda}L$ for all sufficiently small $\beta>0$. We can therefore define
\[P_{z_{0},\beta} = \frac{1}{2\pi i}\oint_{C(z_{0},\varepsilon)} (zI-J_{\beta,\lambda}L )^{-1} dz.\]

The uniform bound \eqref{bd-Jbeta-L} and the strong convergence \eqref{conv-str} allow us to apply dominated convergence on the circle. Hence
\[P_{z_{0},\beta}(\omega) \rightarrow P_{z_{0}}(\omega)\]
for every $\omega\in X_{k,s,\mathbb C}$. Choose a nonzero $\omega$ in the range of $P_{z_0}$. Then $P_{z_0,\beta}\omega\to\omega$, so $P_{z_0,\beta}\ne0$ for all sufficiently small $\beta>0$. The circle therefore encloses a spectral point of $J_{\beta,\lambda}L$. By Lemma~\ref{spectral-location}, this point is an eigenvalue with real part at least $z_0/2$.
\end{proof}

\end{document}